\documentclass[12pt,reqno]{amsart}
\usepackage{amsmath, amssymb}
\usepackage{lineno}
\usepackage{geometry}
\usepackage{url}
\usepackage{xcolor}

\usepackage [english]{babel}
\begin{document}
	\theoremstyle{plain}
	\newtheorem{thm}{Theorem}[section]
	\newtheorem{theorem}[thm]{Theorem}
	\newtheorem*{thm2}{Theorem 2}
	\newtheorem{lemma}[thm]{Lemma}
	\newtheorem{prop}[thm]{Proposition}
	\newtheorem{proposition}[thm]{Proposition}
	\newtheorem{assumption}[thm]{Assumption}
	\newtheorem{conjecture}[thm]{Conjecture}
    	\newtheorem{setup}[thm]{Setup}
	\theoremstyle{definition}
	\newtheorem{notations}[thm]{Notations}
	\newtheorem{corollary}[thm]{Corollary}
	\newtheorem{notation}[thm]{Notation}
	\newtheorem{remark}[thm]{Remark}
	\newtheorem{definition}[thm]{Definition}
	\newtheorem{example}[thm]{Example}
	\newtheorem{claim}[thm]{Claim}
	\newtheorem{Ackn}[thm]{Acknowledgement} 
	    \newtheorem{conclusion}[thm]{Conclusion}
	\numberwithin{equation}{section}
	\newcounter{elno}                \newcommand{\mc}{\mathcal}
	\newcommand{\mb}{\mathbb}
	\newcommand{\surj}{\twoheadrightarrow}
	\newcommand{\inj}{\hookrightarrow} \newcommand{\zar}{{\rm zar}}
	\newcommand{\an}{{\rm an}} \newcommand{\red}{{\rm red}}
	\newcommand{\Rank}{{\rm rk}} \newcommand{\codim}{{\rm codim}}
	\newcommand{\rank}{{\rm rank}} \newcommand{\Ker}{{\rm Ker \ }}
	\newcommand{\Pic}{{\rm Pic}} \newcommand{\Div}{{\rm Div}}
	\newcommand{\Hom}{{\rm Hom}} \newcommand{\im}{{\rm im}}
	\newcommand{\Spec}{{\rm Spec \,}} \newcommand{\Sing}{{\rm Sing}}
	\newcommand{\sing}{{\rm sing}} \newcommand{\reg}{{\rm reg}}
	\newcommand{\Char}{{\rm char}} \newcommand{\Tr}{{\rm Tr}}
	\newcommand{\Gal}{{\rm Gal}} \newcommand{\Min}{{\rm Min \ }}
	\newcommand{\Max}{{\rm Max \ }} \newcommand{\Alb}{{\rm Alb}\,}
	\newcommand{\GL}{{\rm GL}\,} 
	\newcommand{\ie}{{\it i.e.\/},\ } \newcommand{\niso}{\not\cong}
	\newcommand{\nin}{\not\in}
	\newcommand{\soplus}[1]{\stackrel{#1}{\oplus}}
	\newcommand{\by}[1]{\stackrel{#1}{\rightarrow}}
	\newcommand{\overbar}[1]{\mkern 1.5mu\overline{\mkern-1.5mu#1\mkern-1.5mu}\mkern 1.5mu}

	\newcommand{\longby}[1]{\stackrel{#1}{\longrightarrow}}
	\newcommand{\vlongby}[1]{\stackrel{#1}{\mbox{\large{$\longrightarrow$}}}}
	\newcommand{\ldownarrow}{\mbox{\Large{\Large{$\downarrow$}}}}
	\newcommand{\lsearrow}{\mbox{\Large{$\searrow$}}}
	\renewcommand{\d}{\stackrel{\mbox{\scriptsize{$\bullet$}}}{}}
	\newcommand{\dlog}{{\rm dlog}\,} 
	\newcommand{\longto}{\longrightarrow}
	\newcommand{\vlongto}{\mbox{{\Large{$\longto$}}}}
	\newcommand{\limdir}[1]{{\displaystyle{\mathop{\rm lim}_{\buildrel\longrightarrow\over{#1}}}}\,}
	\newcommand{\liminv}[1]{{\displaystyle{\mathop{\rm lim}_{\buildrel\longleftarrow\over{#1}}}}\,}
	\newcommand{\norm}[1]{\mbox{$\parallel{#1}\parallel$}}
		\newcommand{\into}{\hookrightarrow} \newcommand{\image}{{\rm image}\,}
		\newcommand{\Lie}{{\rm Lie}\,} 
		\newcommand{\CM}{\rm CM}
		\newcommand{\sext}{\mbox{${\mathcal E}xt\,$}} 
		\newcommand{\shom}{\mbox{${\mathcal H}om\,$}} 
		\newcommand{\coker}{{\rm coker}\,} 
		\newcommand{\sm}{{\rm sm}}
		\newcommand{\tensor}{\otimes}
		\renewcommand{\iff}{\mbox{ $\Longleftrightarrow$ }}
		\newcommand{\supp}{{\rm supp}\,}
		\newcommand{\ext}[1]{\stackrel{#1}{\wedge}}
		\newcommand{\onto}{\mbox{$\,\>>>\hspace{-.5cm}\to\hspace{.15cm}$}}
		\newcommand{\propsubset} {\mbox{$\textstyle{
					\subseteq_{\kern-5pt\raise-1pt\hbox{\mbox{\tiny{$/$}}}}}$}}
		\newcommand{\sA}{{\mathcal A}}
		\newcommand{\sB}{{\mathcal B}} \newcommand{\sC}{{\mathcal C}}
		\newcommand{\sD}{{\mathcal D}} \newcommand{\sE}{{\mathcal E}}
		\newcommand{\sF}{{\mathcal F}} \newcommand{\sG}{{\mathcal G}}
		\newcommand{\sH}{{\mathcal H}} \newcommand{\sI}{{\mathcal I}}
		\newcommand{\sJ}{{\mathcal J}} \newcommand{\sK}{{\mathcal K}}
		\newcommand{\sL}{{\mathcal L}} \newcommand{\sM}{{\mathcal M}}
		
		\newcommand{\sN}{{\mathcal N}} \newcommand{\sO}{{\mathcal O}}
		\newcommand{\sP}{{\mathcal P}} \newcommand{\sQ}{{\mathcal Q}}
		\newcommand{\sR}{{\mathcal R}} \newcommand{\sS}{{\mathcal S}}
		\newcommand{\sT}{{\mathcal T}} \newcommand{\sU}{{\mathcal U}}
		\newcommand{\sV}{{\mathcal V}} \newcommand{\sW}{{\mathcal W}}
		\newcommand{\sX}{{\mathcal X}} \newcommand{\sY}{{\mathcal Y}}
		\newcommand{\sZ}{{\mathcal Z}} \newcommand{\ccL}{\sL}
		\newcommand{\A}{{\mathbb A}} \newcommand{\B}{{\mathbb
				B}} \newcommand{\C}{{\mathbb C}} \newcommand{\D}{{\mathbb D}}
		\newcommand{\E}{{\mathbb E}} \newcommand{\F}{{\mathbb F}}
		\newcommand{\G}{{\mathbb G}} \newcommand{\HH}{{\mathbb H}}
		\newcommand{\I}{{\mathbb I}} \newcommand{\J}{{\mathbb J}}
		\newcommand{\M}{{\mathbb M}} \newcommand{\N}{{\mathbb N}}
		\renewcommand{\P}{{\mathbb P}} \newcommand{\Q}{{\mathbb Q}}
		
		\newcommand{\R}{{\mathbb R}} \newcommand{\T}{{\mathbb T}}
		\newcommand{\Z}{{\mathbb Z}}
		\makeatother
        \title{On Hilbert ideal of abelian bireflection groups}
        \author{Harshit Jain, Mandira Mondal}
        \address{IIT Jodhpur, Karwar, Rajasthan 342037, India}
        \email{p23ma0008@iitj.ac.in}

        \address{University of Hyderabad, Telangana 500046, India}
        \email{mandirammath@gmail.com, mandira@uohyd.ac.in}
        \thanks{MM thanks Department of Science and Technology, Government of India for the grant DST/INSPIRE/04/2021/001549.}
        
        \begin{abstract}
            Let $K$ be a field of characteristic $p>0$, $V$ be a finite dimensional $K$-vector space and let $G\subseteq GL(V)$ be an abelian $p$-group generated by bireflections. We show that the Hilbert ideal for the action of $G$ can be generated by homogeneous invariants of degree $\leq |G|$. This proves a conjecture by Derksen and Kemper for abelian $p$-groups generated by bireflections.
            
          \end{abstract}
\maketitle


\section{Introduction}

Let $G$ be a finite group and let $V$ be a finite-dimensional representation of $G$ over a field $K$. This action induces an action on the dual space $V^*$, given by $\sigma(f)=f\circ \sigma^{-1}$ for $\sigma\in G$ and $f\in V^*$ which extends to an action of $G$ on $S:=K[V] = \mbox{Sym}(V^*)$ by graded $K$-algebra automorphisms, and the ring of invariants
$$
S^G := \{ f \in S \mid \sigma(f) = f \ \ \forall \sigma \in G \}
$$
is the subring consisting of all invariant polynomials. A central question in the invariant theory of finite groups is to bound the degrees of elements in a minimal generating set of $S^G$. The smallest integer $n$ such that $S^G$ can be generated by invariant polynomials of degrees at most $n$ is called the Noether number, $\beta(S^G)$. When $|G|$ is invertible in $K$, i.e., in the non-modular case, it is known that $\beta(S^G) \le |G|$. In the modular case, i.e., when $\operatorname{char}(K)=p>0$ divides $|G|$, no such bound depending only on $|G|$ is possible \cite{Ric90}. The best general bound currently known (if $|G|>1$), due to Symonds, is that $\beta(S^G)\leq \dim(V)(|G|-1)$ \cite{Symonds2011}.

A closely related and, in several respects, better-behaved object is the \textit {Hilbert ideal}
$$
\mathfrak{h}_{G, S} := S^G_{+} \cdot S,
$$
the ideal of $S$ generated by invariants of positive degree. It is immediate from the Noether bound in the non-modular case, that $\mathfrak{h}_{G, S}$ is always generated by invariants of degree at most $|G|$. But in the modular case it remains one of the central open problems of the subject, conjectured by Derksen and Kemper \cite[Conjecture 3.2.6 (b)]{DerksenKemperComputationalInvariantThy2ed2015}. It is known only for some particular classes of representations, e.g. for indecomposable representations of a cyclic group of prime order $C_p$ \cite{Sezer2007}, for permutation modules and more generally trivial source modules \cite{Fleischmann2000}, for indecomposable representations of $C_{p^2}$ in a suitable dimension range \cite{ErkuşMadran2015}, for a class of representations of the dihedral group $D_{2p}$ in characteristic two \cite{KohlsSezer2012}, and for generalised Nakajima groups \cite{KumminiMondal2022}. The latter class of groups contains the abelian transvection groups as a subclass \cite{JainMondalGNak}. In this note we prove the conjecture for abelian $p$-groups generated by bireflections. 
Our main result is the following:

\begin{theorem}\label{theorem:maintheoremdegreeboundgenHilbertideal}
    Let $K$ be a field of characteristic $p>0$, let $V$ be a finite dimensional $K$ vector space and let $G\subseteq GL(V)$ be a finite abelian $p$-group generated by bireflections. Then the Hilbert ideal $\mathfrak{h}_{G, S}$ is generated by homogeneous invariants of degree $\leq |G|$.
\end{theorem}

Recall that an element $1\neq \sigma\in\mathrm{GL}(V)$ is a \emph{pseudoreflection} 
its fixed subspace $V^\sigma$ has codimension~$1$, and a \emph{bireflection} if
$\operatorname{codim}V^\sigma\le 2$. A subgroup $G\le\mathrm{GL}(V)$ is a
\emph{pseudoreflection group} (respectively, a \emph{bireflection group}) if it is
generated by pseudoreflections (respectively, by bireflections). In the non-modular case, the
Shephard--Todd--Chevalley theorem
characterises pseudoreflection groups as precisely the finite groups $G$ for which
$S^G$ is a polynomial ring. Serre showed the implication
``$S^G$ is a polynomial ring $\Rightarrow$ $G$ is a pseudoreflection group'' holds
in every characteristic. Bireflection groups play the analogous role for complete
intersections.  If $S^G$ is a complete intersection, then
$G$ is a bireflection group \cite{KacWatanabe1982}. Unlike the non-modular Shephard--Todd--Chevalley theorem, the
converse fails \cite[Remark~2]{KacWatanabe1982}. Bireflection groups are
of special interest in modular invariant theory, where $S^G$ need not be
Cohen--Macaulay. Kemper \cite{Kemper1999} showed that if $G$ is a $p$-group and
$S^G$ is Cohen--Macaulay, then $G$ is generated by bireflections.
The converse of Kemper's theorem fails. There are abelian $p$-groups generated
by transvections \cite{Nakajima1980} with invariant rings that are not
Cohen-Macaulay \cite[Example~3.10]{Kemper1999}. In particular,
Theorem~\ref{theorem:maintheoremdegreeboundgenHilbertideal} applies to groups whose invariant rings are not
Cohen--Macaulay.

We describe the method briefly. Fix a basis of $V^*$ for which every element of $G$ acts by an upper triangular unipotent matrix \cite[Proposition 4.0.2]{CampbellWehlauModularInvThy11}. For any bireflection $\sigma\in G$ the subspace $(\sigma-1)V^*$ has dimension at most $2$, and the triangular basis determines a line $Kl_\sigma$ in it (see beginning of Section $3$). We show that for two bireflections $\sigma,\tau\in G$, \[(\sigma-1)(\tau-1)V^*\subseteq Kl_\sigma\cap Kl_\tau\] and that this product is $0$ if either $\sigma$ or $\tau$ is a transvection. As a consequence all the linear forms $l_\sigma\in (V^*)^G$. A minimal generating set of $G$ consisting of bireflections splits into transvections and classes of pure bireflections sharing the same line $Kl_\sigma$. Consequently, we derive certain structural facts of the other linear forms attached to each class and use a linear algebra argument to produce a basis of $(V^G)^\perp$ each of whose elements has a controlled orbit size (Corollary \ref{corollary:orbitbound}). Using this basis we prove that the relative Hilbert ideal $\mathfrak{h}_{G,S, V^G}:=((V^G)^\perp S\cap S^G)S$ is generated by homogeneous invariants of degree $\leq |G|$ (Theorem \ref{theorem:mainrelativehilbertideal}). 

\section{Preliminaries}
Throughout this note, $K$ is a field of characteristic $p>0$, $V$ is a finite dimensional $K$-vector space and $G\subseteq GL(V)$ is a $p$-group. There is a basis $\{v_1,\ldots,v_n\}$ of $V$ for which the action of $g$ on $V$ is lower triangular and unipotent for each $g\in G$, i.e. $gv_i-v_i\in \langle v_{i+1},\ldots,v_n\rangle$ for all $g\in G$ and $i\in \{1,\ldots n\}$. Let $\{x_1,\ldots,x_n\}$ be the dual basis of $V^*$. Then the action of $G$ on $V^*$ with respect to the dual basis is upper triangular and unipotent. In fact the matrix of $g$ on $V^*$ with respect to the basis $\{x_1,\ldots,x_n\}$ is the inverse transpose of the matrix of $g$ on $V$ with respect to the basis $\{v_1,\ldots,v_n\}$. 

\begin{lemma}
For $g\in G$, $(g-1)V^*=(V^g)^\perp$. If $G$ is generated by $\mathcal{P}\subseteq G$, then $(V^G)^\perp=\sum_{\tau\in \mathcal{P}}(\tau-1)V^*$.
\end{lemma}

\begin{proof}Take $f\in V^*$ and $v\in V^g$. Then $(g-1)(f)v=f(g^{-1}v)-f(v)=0\implies (g-1)V^*\subseteq (V^g)^\perp$. Now the matrix of the map $V^*\to V^*$ given by $f\mapsto gf-f$ is $(g^{-1})^t-1$. Hence $\dim(g-1)V^*=\rank((g^{-1})^t-1)=\rank(g-1)=\codim V^g$ (since $\ker(g-1)=V^g$). 
Since $V^G=\cap_{\tau\in \mathcal{P}} V^\tau$, we have $(V^G)^\perp=\sum_{\tau\in \mathcal{P}}(V^\tau)^\perp=\sum_{\tau\in \mathcal{P}}(\tau-1)V^*$. 
\end{proof}

\begin{definition}%
[\protect{\cite[p.~406]{BroerInvThyAbelianTransvGps2010}}]
Let $W \subseteq V^G$ be a subspace. The
\textit{Hilbert ideal of $G$ in $S$ with respect to $W$}, denoted
$\mathfrak{h}_{G,S,W}$,
is the $S$-ideal $((W^\perp S) \cap S^G)S$,
where $W^\perp = \ker (V^* \to W^*)$,
i.e., the subspace of linear forms on $V$ that vanish on $W$.
\end{definition}

Note that the Hilbert ideal $\mathfrak{h}_{G,S}$ of $G$ in $S$
is $\mathfrak{h}_{G,S,0}$. Since $W^\perp$ and $S^G$ both are graded, $\mathfrak{h}_{G,S,W}$ is a graded ideal.
For $0 \leq i \leq n$,
let $W^{(i)}$ be the $n-i$ dimensional subspace
$W^{(i)} =K\langle v_{i+1},\ldots, v_n\rangle$.

The following lemma is a restatement of \cite[Lemma 2.5, Lemma 2.6]{KumminiMondal2022} in the form we need.
\begin{lemma}
\label{lemma:completeIntersectionanddegreebound}
Let $G'$ be a subgroup of $G$ such that $W^{(j_0)}\subseteq V^{G'}$ for
some $j_0\in\{0,\ldots, n-1\}$.
Then for all $j\geq j_0$,
$$
\mathfrak{h}_{G', S, W^{(j)}} =
\mathfrak{h}_{G', S, W^{(j_0)}} + (F_{j_0+1},\ldots, F_j)
$$
where
$F_i \in
((W^{(i)})^\perp S\cap S^{G'})\setminus ((W^{(i-1)})^\perp S\cap S^{G'})$  are homogeneous of degree $\leq |G'|$ for
all $i=j_0+1,\ldots,j$.
\end{lemma}

\subsection{Locally finite higher derivations.}We recall the $K$-linear locally finite iterative higher derivations and some of their properties from \cite{ElmerSezer2018}. Let $x_j$ be a terminal variable for the action of $G$, i.e. $K\langle \{x_1,\cdots,x_n\} \setminus \{x_j\} \rangle$ is a $K[G]$-submodule of $V^*$. Then we define locally finite iterative higher derivations $\Delta_{x_j}^{(l)}:S \to S$ as follows. Let $t$ be a variable and extend the action of $G$ on $S[t]$ with $G$ acting on $t$ trivially. Let $\psi_j : S \to S[t]$ such that \[\psi_j(x_i) = \begin{cases}
 x_i & \text{if } i \neq j \\
  x_j +t  & \text{if } i = j
\end{cases} \]
We define $\Delta_{x_j}^{(l)}$ by $\psi_j(f) = \sum \Delta_{x_j}^{(l)}(f)t^l$.
Since $x_j$ is a terminal variable $\sigma(\psi_j(f)) = \psi_j(\sigma(f))$ for any $f \in S$ and $\sigma\in G$. If $f \in S^G$ then 
\[\sum \sigma(\Delta_{x_j}^{(l)}(f))t^l = \sigma(\psi_j(f)) = \psi_j(\sigma(f)) = \psi_j(f) = \sum \Delta_{x_j}^{(l)}(f)t^l\]
We can see that $\sigma(\Delta_{x_j}^{(l)}(f))=\Delta_{x_j}^{(l)}(f)$, i.e., $\Delta_{x_j}^{(l)}(f)\in S^G$. Note the following properties of $\Delta^{(l)}_{x_j}$. Let $f,h\in S$ and $l\ge0$.
\begin{enumerate}
\item $\Delta^{(0)}_{x_j}(f)=f$ and
$\Delta^{(l)}_{x_j}(fh)=\sum_{i=0}^{l}\Delta^{(i)}_{x_j}(f)\,
\Delta^{(l-i)}_{x_j}(h)$.
\item If $f$ does not involve $x_j$, then
$\Delta^{(l)}_{x_j}(fh)=f\,\Delta^{(l)}_{x_j}(h)$.
\item $\Delta^{(l)}_{x_j}(x_j^m)=\binom{m}{l}x_j^{m-l}$, where $\binom{m}{l}=0$
for $l>m$.
\end{enumerate}

\begin{lemma}\label{lemma:derivations}
Let $x_j$ be a terminal variable, and let $U\subseteq V^*$ be a subspace spanned
by some of the basis elements $x_i$ with $i\neq j$. Then for every $l\ge0$,
$\Delta^{(l)}_{x_j}\bigl((US)\cap S^G\bigr)\subseteq(US)\cap S^G$ and
$\Delta^{(l)}_{x_j}\bigl(((US)\cap S^G)S\bigr)\subseteq((US)\cap S^G)S$.
\end{lemma}

\begin{proof}
 Let $f\in(US)\cap S^G$. Then $\Delta^{(l)}_{x_j}(f)\in S^G$. Writing
$f=\sum_k u_kh_k$ with $u_k$ in the given basis of $U$, which does not involve
$x_j$, property (2) gives
$\Delta^{(l)}_{x_j}(f)=\sum_k u_k\Delta^{(l)}_{x_j}(h_k)\in US$. The second
inclusion follows from the first and property (1), applied to $hf$ with $h\in S$.

\end{proof}

\subsection{A lower bound for $|G|$.} Let $G$ be a finite group and $\Phi(G)$ be its Frattini subgroup, i.e., it is intersection of all maximal subgroups of $G$. If $G$ is a $p$-group then $G/\Phi(G)$ is an elementary abelian group. Any bireflection $\sigma\in G$ has order $p$ if $p$ is odd, or order dividing $4$, if $p=2$.

Let $P$ be a minimal generating set (with respect to inclusion) of $G$ consisting of bireflections. By Burnside basis theorem \cite{Burnside1911}, if $|G/\Phi(G)|=p^d$ then every minimal generating set of $G$ must have cardinality $d$. Hence $|G|\geq |G/\Phi(G)|\geq p^{|P|}$. 

If $G$ is an abelian group generated by bireflections and $p\neq 2$, then $\Phi(G)=G^p[G,G]=\{1\}$. Hence $G$ itself is an elementary abelian $p$-group of rank $|P|$ and $|G|=p^{|P|}$. If $p=2$, then $|G/\Phi(G)|=2^{|P|}$ and $2^{|P|}\leq |G|\leq 4^{|P|}$.

\section{Pairs of commuting bireflections}
An element $\sigma \in G$ is called a bireflection if $\sigma\neq 1$ and it fixes a subspace  of $V$ codimension less than or equal to $2$. The element $\sigma$ is called a transvection if $\codim ~V^\sigma=1$, we call it a pure bireflection if $\codim ~V^\sigma=2$. We fix a triangular basis $\mathcal{B}=\{x_1,\ldots,x_n\}$ of $V^*$. For any $f\in V^*$, define $\beta(f)=\min\{i\mid f\in K\langle x_1,\ldots,x_i\rangle\}$. For $\sigma\in G$, define $\beta(\sigma)=\max\{\beta((\sigma-1)x)\mid x\in V^*\}$. Hence $(\sigma-1)f\in K\langle x_1,\ldots,x_{\beta(f,\sigma)}\rangle$ where $\beta(f,\sigma)=\min\{\beta(f)-1,\beta(\sigma)\}$.

By Lemma 2.1 $(\sigma-1)V^*=(V^\sigma)^\perp$ has dimension $1$ or $2$. Let $\sigma\in G$ be a transvection. Choose $l_\sigma\in V^*$ such that $(\sigma-1)V^*=Kl_\sigma$ (i.e. $l_\sigma$ can be chosen to be any nonzero element of $(\sigma-1)V^*$). Define $\lambda_\sigma:V^*\to K$ by $\sigma(f)-f=\lambda_\sigma(f)l_\sigma$. If $\beta(f)\leq \beta(l_\sigma)$, then $f\in (V^*)^\sigma$. In particular $l_\sigma\in (V^*)^\sigma$.

Let $\sigma\in G$ be a pure bireflection. Let $\phi:(\sigma-1)V^*\to K\langle x_{\beta(\sigma)}\rangle$ be the projection map. Note that $\phi$ is surjective and $\Ker \phi=(\sigma-1)V^*\cap K\langle x_1,\ldots,x_{\beta(\sigma)-1}\rangle$ is a subspace of dimension $1$. We choose $l_\sigma$ such that $\Ker \phi=Kl_\sigma$ and $l_\sigma'\in (\sigma-1)V^*$ with $\beta(l_\sigma')=\beta(\sigma)$. Hence $\beta(l_\sigma)<\beta(l_\sigma')$. Define linear forms $\lambda_\sigma, \lambda_\sigma': V^*\to K$ by $\sigma(f)-f=\lambda_\sigma(f)l_\sigma+\lambda_\sigma'(f)l_\sigma'$. It is clear that if $\beta(f)\leq\beta(l_\sigma)$, then $\lambda_\sigma(f)=\lambda_\sigma'(f)=0\implies f\in (V^*)^\sigma$ and if $\beta(f)\leq\beta(l_\sigma')$, then $\lambda_\sigma'(f)=0$. Hence $l_\sigma\in (V^*)^\sigma$ and $\lambda_{\sigma}'(l_\sigma')=0$.

\begin{lemma}\label{lemma:lsigmaltau}
Let $\sigma, \tau\in G$ be commuting bireflections. Then $(\sigma-1)(\tau-1)V^*\subseteq Kl_\sigma\cap Kl_\tau$. Moreover, $(\sigma-1)(\tau-1)V^*=0$ if either $\sigma$ or $\tau$ is a transvection.
\end{lemma}

\begin{proof}
Let $f\in V^*$. Since $\sigma$ and $\tau$ commute, we have $(\sigma-1)(\tau-1)f=(\tau-1)(\sigma-1)f$. Write $y=(\sigma-1)f$ and $x=(\tau-1)(\sigma-1)f=(\tau-1)y$. Hence $\beta(y)\leq \beta(\sigma)$ and $\beta(x)\leq \min\{\beta(y)-1,\beta(\tau)\}\leq \beta(\sigma)-1$. Hence $x\in (\sigma-1)V^*\cap K\langle x_1,\ldots,x_{\beta(\sigma)-1}\rangle=Kl_\sigma$ if $\sigma$ is a pure bireflection, or $0$, if $\sigma$ is a transvection. Exchanging the role of $\sigma$ and $\tau$, we get the result. 
\end{proof}

\begin{corollary}\label{corollary:lsigmaltau}Let $\sigma, \tau\in G$ be commuting bireflections.
\begin{enumerate}
\item If either $\sigma$ or $\tau$ is a transvection, or if $Kl_\sigma\neq Kl_\tau$, then $(\tau-1)V^*\subseteq (V^*)^\sigma$ and $(\sigma-1)V^*\subseteq (V^*)^\tau$.
\item If $\sigma$ and $\tau$ are pure bireflections and $Kl_\sigma=Kl_\tau$, then $l_\sigma, l_\tau\in (V^*)^{\langle \sigma, \tau\rangle}$ and $\lambda_{\sigma}'((\tau-1)V^*)=0=\lambda_{\tau}'((\sigma-1)V^*)$. 
Moreover, if we choose $l_\sigma=l_\tau$, then 
$$\lambda_{\sigma}'(f)\lambda_\tau(l_\sigma')=\lambda_{\tau}'(f)\lambda_\sigma(l_\tau') \textnormal{~for all~}f\in V^*.$$
\end{enumerate}
\end{corollary}
\begin{proof}
Proof of $(1)$: In this case we have $(\sigma-1)(\tau-1)=(\tau-1)(\sigma-1)=0$.

Proof of $(2)$: Since $l_\sigma=al_\tau$ for some $a\in K^*$, we have $l_\sigma, l_\tau\in (V^*)^{\langle \sigma,\tau\rangle}$. Since $(\sigma-1)((\tau-1)V^*)\subseteq Kl_\sigma$, we have $\lambda_{\sigma}'((\tau-1)V^*)=0$, similarly we get the result for $\lambda_{\tau}'$. Since $\lambda_{\sigma}'((\tau-1)V^*)=0$, we have $(\sigma-1)(\tau-1)f=\lambda_\sigma((\tau-1)(f))l_\sigma=\lambda_\sigma(\lambda_\tau(f)l_\tau+\lambda_{\tau}'(f)l_{\tau}')l_\sigma=\lambda_\sigma(l_\tau')\lambda_{\tau}'(f)l_\sigma$. Similar argument exchanging role of $\tau$ and $\sigma$ gives $(\sigma-1)(\tau-1)f=\lambda_\tau(l_\sigma')\lambda_{\sigma}'(f)l_\sigma$.
\end{proof}

\begin{setup}\label{setup}
    Let $G\subseteq GL(V)$ be an abelian bireflection group and let $\mathcal{P}$ be a generating set of $G$ consisting of bireflections, minimal with respect to inclusion. Let $\mathcal{P}_0\subset \mathcal{P}$ be the set of transvections, partition $\mathcal{P}\setminus \mathcal{P}_0$ into classes $\mathcal{P}_1,\ldots, \mathcal{P}_k$ under the equivalence relation $\sigma\simeq \tau$ if and only if $Kl_\sigma=Kl_\tau$ for two pure bireflections $\sigma, \tau\in \mathcal{P}$. For $i\in \{1,\ldots,k\}$, choose a non-zero linear form $l_i$ from the common line $(\sigma-1)V^*\cap K\langle x_1,\ldots, x_{\beta(\sigma)-1}\rangle$ for any $\sigma\in \mathcal{P}_i$ and set $l_\tau=l_i$ for all $\tau \in \mathcal{P}_i$.
\end{setup}

\begin{proposition}\label{proposition:whoiswherewrtP} Let $G$ be an abelian bireflection group and follow the notations as in Setup \ref{setup}. Then
\begin{enumerate}
    \item $l_\sigma\in (V^*)^G$ for all $\sigma\in \mathcal{P}$.
    \item $(V^G)^\perp=K\langle l_\sigma\mid \sigma\in \mathcal{P}\rangle+K\langle l_\sigma'\mid \sigma\in \mathcal{P}\setminus \mathcal{P}_0\rangle$.
    \item Let $i\in \{1,\ldots, k\}$. Then $K\langle l_{\sigma}'\mid \sigma\in P_i\rangle\subseteq (V^*)^{\langle P_j\rangle}$ for all $j\in \{1, \ldots, k\}\setminus \{i\}$.
\end{enumerate}
    \end{proposition}
\begin{proof}
Proof of $(1)$: We know $l_\sigma\in (V^*)^\sigma$ for any $\sigma\in \mathcal{P}$. Take $\tau\in \mathcal{P}$ with $\tau\neq \sigma$. If either $\tau$ or $\sigma$ is a transvection or if both $\tau,\sigma\in \mathcal{P}\setminus \mathcal{P}_0$ with $Kl_\tau\neq Kl_\sigma$, then $(\tau-1)(\sigma-1)=0$; since $l_\sigma\in (\sigma-1)V^*$, we have $\tau(l_\sigma)=l_\sigma$. If $\tau,\sigma\in \mathcal{P}\setminus \mathcal{P}_0$, with $Kl_\tau=Kl_\sigma$, then $l_\sigma=l_\tau\in (V^*)^\tau$. Thus $l_\sigma\in (V^*)^\tau$ for all $\tau\in \mathcal{P}$, hence $l_\sigma\in (V^*)^G$.

Proof of $(2)$: $(V^G)^\perp=\sum_{\sigma\in \mathcal{P}}(\sigma-1)V^*=K\langle l_\sigma\mid \sigma\in \mathcal{P}\rangle+K\langle l_\sigma'\mid \sigma\in \mathcal{P}\setminus \mathcal{P}_0\rangle$.

Proof of $(3)$: Take $\sigma\in \mathcal{P}_i$ and $\tau\in \mathcal{P}_j$ with $j\neq i$. Then $(\tau-1)(\sigma-1)V^*\subseteq Kl_j\cap Kl_i=0$ implying $\tau(l_\sigma')=l_\sigma'$.
\end{proof}

\section{Main theorem}

\begin{lemma}\label{lemma:orbitbound}
    Let $P\subseteq GL(V)$ be an abelian bireflection group generated by the pure bireflections $\sigma_1,\ldots,\sigma_s$ such that $Kl_{\sigma_i}=Kl_{\sigma_j}$ for all $i\neq j$. Then there exists a basis $\{u_1,\ldots,u_r\}$ of $K\langle l_{\sigma_i}'\mid i=1,\ldots,s\rangle$ such that 
    $\sum_{i=1}^r (|Pu_i|-1)\leq p^s-1$ (here $Pu_i$ denotes the orbit of $u_i$ for the action of $P$ on $V^*$).
\end{lemma}
\begin{proof}
Choose a non-zero linear form $x$ from the common line $Kl_{\sigma_1}$ and set $l_{\sigma_i}=x$ for all $i=1,\ldots,s$. Let $\{w_1,\ldots, w_r\}~ (r\leq s)$ be a basis of $K\langle l'_{\sigma_1},\ldots,l'_{\sigma_s}\rangle$. Set $\delta\in M_{s\times r}(K)$ with $\delta_{ij}=\lambda_{\sigma_i}(w_j)$ for $i=1,\ldots,s, j=1,\ldots,r$. Note that $r\leq s$.

Suppose $\rank(\delta)=r-k ~(0\leq k\leq r)$. There are $r-k$ columns $C_{j_1}(\delta),\ldots, C_{j_{r-k}}(\delta)$ of $\delta$ which are a basis of the column space of $\delta$. After reordering  $\{w_1,\ldots, w_r\}$ if necessary, we may assume the columns $C_{k+1}(\delta),\ldots, C_r(\delta)$ spans the column space. Write $C_j(\delta)=\sum_{i=k+1}^r a_{ij}C_{i}(\delta)$ for all
$j=1,\ldots,k$ with $a_{ij}\in K$.  For $j=1,\ldots,k$, set $u_j=w_j-\sum_{i=k+1}^r a_{ij}w_i$. Hence $\lambda_{\sigma_i}(u_j)=0$ for all $i=1,\ldots,s$. By Corollary \ref{corollary:lsigmaltau}(2) and the fact that $\lambda_{\sigma}'(l_\sigma')=0$, $\lambda_{\sigma_i}'(u_j)=0$ for all $i=1,\ldots,s$. Hence each $u_j$ is fixed by all $\sigma_1,\ldots,\sigma_s$. 

The $s\times(r-k)$ matrix $C:=[C_{k+1}(\delta),\ldots,C_{r}(\delta)]$ has rank $r-k$. Choose $r-k$ rows of $C$, say $R_{i_1}(C),\ldots, R_{i_{r-k}}(C)$ which are linearly independent in $K^{r-k}$. Let $\bar{\delta}$ be the matrix obtained from $\delta$ by deleting the first $k$ columns and all rows except the $i_1,\ldots,i_{r-k}$ th rows, i.e., $\bar{\delta}_{\alpha,\beta}=\delta_{i_\alpha, k+\beta}$ for $1\leq \alpha,\beta\leq r-k$. Then $\bar{\delta}$ is nonsingular. Let $E=(e_{\alpha,\beta})_{1\leq \alpha, \beta\leq r-k}$ be its inverse. For $j=k+1,\ldots,r$, set $u_j=\sum_{\beta=1}^{r-k}e_{\beta,j-k}w_{k+\beta}$. Then $\lambda_{\sigma_{i_\alpha}}(u_j)=\sum_{\beta=1}^{r-k}e_{\beta,j-k}\lambda_{\sigma_{i_\alpha}}(w_{k+\beta})=\sum_{\beta=1}^{r-k}e_{\beta,j-k}\bar{\delta}_{i_{\alpha},\beta}=(\bar{\delta}E)_{i_\alpha, j-k}=1$ if $\alpha=j-k$ and $0$ otherwise. Again use Corollary \ref{corollary:lsigmaltau}(2) and $\lambda_{\sigma}'(l_\sigma')=0$ to get $u_j$ is fixed by all $\sigma_i$ for $i=\{i_1,\ldots,i_{r-k}\}\setminus \{i_{j-k}\}$. 

Note that the transition matrix for $\{u_1,\ldots,u_r\}$ from $\{w_1,\ldots,w_r\}$ is of the form
$\begin{pmatrix}
I_k &0_{k\times(r-k)}\\
B_{(r-k)\times k}&E\end{pmatrix}$ which is nonsingular. Hence $\{u_1,\ldots, u_r\}$ is a basis of $K\langle w_1,\ldots,w_r\rangle$.

By construction, $|P{u_j}|=1$ for $j=1,\ldots,k$ and $|P{u_j}|\leq p^{s-(r-k)+1}$ for $j=k+1,\ldots,r$. Thus $\sum_{j=1}^r (|P{u_j}|-1)\leq (r-k)(p^{s-r+k+1}-1)$.
If $r-k=0$ the sum is $0$. Otherwise $r-k\le 2^{r-k-1}\le p^{r-k-1}$, so
$(r-k)\,p^{s-(r-k)+1}\le p^s$ and hence
$(r-k)\bigl(p^{s-(r-k)+1}-1\bigr)\le p^s-(r-k)<p^s$.
\end{proof}

\begin{corollary}\label{corollary:orbitbound}
    Let $G\subseteq GL(V)$ be an abelian bireflection group and let $\mathcal{P}$ be a minimal generating set of $G$ as in Setup \ref{setup}. For each $i\in \{1,\ldots,k\}$, there exists a basis $\{u_1,\ldots,u_r\}$ of $K\langle l_{\sigma}'\mid \sigma\in \mathcal{P}_i\rangle$ such that 
    $\sum_{j=1}^r (|Gu_j|-1)\leq p^{|\mathcal{P}_i|}-1$.
\end{corollary}
\begin{proof}
    Choose a basis $\{u_1,\ldots,u_r\}$ of $K\langle l_{\sigma}'\mid \sigma\in \mathcal{P}_i\rangle$ as guaranteed by Lemma \ref{lemma:orbitbound}. By Corollary \ref{corollary:lsigmaltau}(1) and Proposition \ref{proposition:whoiswherewrtP}, $\{u_1,\ldots,u_r\}\subseteq (V^*)^\sigma$ for all $\sigma\in \mathcal{P}\setminus \mathcal{P}_i$. Hence $|Gu_j|=|\langle \mathcal{P}_i\rangle u_j|$ for all $j=1,\ldots,r$ and the result follows by Lemma \ref{lemma:orbitbound}.
\end{proof}

\begin{theorem}\label{theorem:mainrelativehilbertideal}Let $G\subseteq \GL(V)$ be an abelian bireflection group. Then the relative Hilbert ideal $\mathfrak{h}_{G,S, V^G}$ is generated by homogeneous invariant polynomials of degree $\leq |G|$.
\end{theorem}

\begin{proof}
Let $\mathcal{P}$ be a minimal generating set of $G$ as in Setup \ref{setup}. Let $\{x_{1},\ldots, x_{r_0}\}$ be a basis of $U_0:=K\langle \{l_{\sigma}\mid \sigma\in \mathcal{P}\}\rangle$. For $i=1,\ldots,k$, set $U_i=U_{i-1}+K\langle l_{\sigma}'\mid \sigma\in \mathcal{P}_i\rangle$ inductively. By Corollary \ref{corollary:orbitbound}, there is a basis of $K\langle l_{\sigma}'\mid \sigma\in \mathcal{P}_i\rangle$ such that the orbits of its elements satisfy the bound there. We may choose the elements $\{u_{i1},\ldots, u_{i,r_i}\}$ from the basis whose image form a basis of $U_i/U_{i-1}$. Hence  $\sum_{j=1}^{r_i} (|Gu_{ij}|-1)\leq p^{|\mathcal{P}_i|}-1$ for all $i=1,\ldots,k$ and $\{u_{ij}\mid i=1,\ldots,k, j=1,\ldots, r_i\}$ along with $\{x_1,\ldots,x_{r_0}\}$ forms a basis of $U_k=(V^G)^\perp$. Rewrite $\{u_{11},\ldots,u_{1,r_1},\ldots, u_{k1},\ldots,u_{k,r_k}\}$ as $\{u_1,\ldots,u_r\}$ with $r=r_1+\cdots+r_k$. Extend $\{x_1,\ldots,x_{r_0}, u_{1},\ldots,u_r\}$ by $z_1,\ldots,z_s$ to form a basis of $V^*$. By Proposition \ref{proposition:whoiswherewrtP}(1), $\{x_1,\ldots,x_{r_0}\}\subseteq (V^*)^G$. Take $\sigma\in \mathcal{P}$. Note that $\lambda_{\tau}'((\sigma-1)V^*)=0$ for any $\tau\in \mathcal{P}\setminus (\mathcal{P}_0\cup\{\sigma\})$ by Corollary \ref{corollary:lsigmaltau}. Moreover if $\sigma$ is a pure bireflection, then $\lambda_{\sigma}'((\sigma-1)V^*)=0$ follows from the discussion before Lemma \ref{lemma:lsigmaltau}. Hence $g(u_i)-u_i\in U_0$ for all $g\in G$ for all $i$. Moreover $g(z_j)-z_j\in U_k$ for all $j=1,\ldots,s$ giving us that $\{x_1,\ldots,x_{r_0}, u_{1},\ldots,u_r,z_1,\ldots,z_s\}$ is a triangular basis of $V^*$ for the action of $G$, and every $z_j$ is a terminal variable.

Let $N_i\in K[x_1,\ldots, x_{r_0}, u_i]$ be an invariant homogeneous polynomial of least degree such that $\deg(N_i)=\deg_{u_i}(N_i)$. Then $d_i=\deg(N_i)\leq |Gu_i|\leq |G|$. For $F\in S$, define $\deg_u(F)=(\deg_{u_1}(F),\ldots,\deg_{u_r}(F))$. Write $F=\sum_{\alpha\in \mathbb{N}^r}f_\alpha u^\alpha$ where $\alpha=(\alpha_1,\ldots, \alpha_r)\in \mathbb{N}^r$, $u^\alpha$ denote the monomial $u_1^{\alpha_1}\cdots u_r^{\alpha_r}$ and $f_\alpha\in K[x_1,\ldots,x_{r_0}, z_1,\ldots,z_s]$. Define $|\deg_u(F)|=\max\{|\alpha|\mid f_{\alpha}\neq 0\}$, where $|\alpha|=\alpha_1+\cdots+\alpha_r$ for $\alpha=(\alpha_1,\ldots,\alpha_r)\in \mathbb{N}^r$. Let
$$T=\{F\in \mathfrak{h}_{G, S, V^G}\mid \deg_{u}(F)\leq (d_1-1,\ldots,d_r-1) \text{~and~} \deg(F)=|\deg_{u}(F)|\},$$ where $\leq$ denote a partial order on $\mathbb{N}^r$ with $(\alpha_1,\ldots,\alpha_r)\leq (\beta_1,\ldots,\beta_r)$ if and only if $\alpha_i\leq \beta_i$ for all $i=1,\ldots,r$. Note that
$d=\sum_{j=1}^r(d_j-1)\le\sum_{j=1}^r(|Gu_j|-1)
\le\sum_{i=1}^k\bigl(p^{|\mathcal{P}_i|}-1\bigr)
\le p^{\sum_{i=1}^k|\mathcal{P}_i|}-1<|G|$. Hence the result will be proved provided the following claim is true.\\

\noindent {\bf Claim: $\mathfrak{h}_{G, S, V^G}=(x_1,\ldots,x_{r_0}, N_1,\ldots,N_r)S+(T)S$.}\\

\noindent \underline{Proof of the claim:} 
By Lemma \ref{lemma:derivations}, $\Delta_{z}^{(j)}(\mathfrak{h}_{G, S, V^G})\subseteq \mathfrak{h}_{G, S, V^G}$ for all $z\in\{z_1,\ldots,z_{s}\}$ and for all $j\in\mathbb{Z}_{\geq 0}$.

Let $F\in U_kS\cap S^G$ be a homogeneous polynomial. Divide by $N_1,\ldots,N_r$ to get $F=\sum_iq_iN_i+F_0$ with $F_0\in \mathfrak{h}_{G, S, V^G}$ and $\deg_{u}(F_0)\leq (d_1-1,\ldots,d_r-1)$. If $|\deg_{u}F_0|=\deg (F_0)$, then $F_0\in T$. Hence $F\in (N_1,\ldots,N_r)S+(T)S$. 

Suppose $|\deg_u(F_0)|<\deg(F_0)$. Write $F_0=\sum_{\beta\in\mathbb{N}^s}f_{0,\beta}z^\beta$
where $\beta=(\beta_1,\ldots,\beta_s)\in\mathbb{N}^s$, $z^\beta$ denote the monomial
$z_1^{\beta_1}\cdots z_s^{\beta_s}$ and $f_{0,\beta}\in K[x_1,\ldots,x_{r_0},u_1,\ldots,u_r]$.
Let $\le_{revlex}$ be the reverse lexicographic monomial order on $\mathbb{N}^s$ with
$(1,0,\ldots,0)<_{revlex}(0,1,\ldots,0)<_{revlex}\cdots<_{revlex}(0,0,\ldots,1)$. Set
$s(F_0)=\{\beta\in\mathbb{N}^s\mid f_{0,\beta}\neq0\}$. Label the elements of
$s(F_0)\setminus\{0\}$ as $\beta^{(i)}$, $i=1,\ldots,m$, such that
$\beta^{(1)}>_{revlex}\beta^{(2)}>_{revlex}\cdots>_{revlex}\beta^{(m)}$. For
$\beta=(\beta_1,\ldots,\beta_s)\in\mathbb{N}^s$, set
$\Delta_z^{(\beta)}=\Delta_{z_1}^{(\beta_1)}\circ\cdots\circ\Delta_{z_s}^{(\beta_s)}$. Set
$F_1=F_0-z^{\beta^{(1)}}\Delta_z^{(\beta^{(1)})}(F_0)
=\sum_{\beta\in s(F_0)\setminus\{\beta^{(1)}\}}f_{0,\beta}z^\beta$.
Note that $F_1\in\mathfrak{h}_{G,S,V^G}$. Having constructed $F_i$ with
$F_i\in\mathfrak{h}_{G,S,V^G}$ as above, we construct $F_{i+1}$ as follows:
$F_{i+1}=F_i-z^{\beta^{(i+1)}}\Delta_z^{(\beta^{(i+1)})}(F_i)$. Note that
$F_{i+1}\in\mathfrak{h}_{G,S,V^G}$. Continue to get
$F_m\in\mathfrak{h}_{G,S,V^G}\cap K[x_1,\ldots,x_{r_0},u_1,\ldots,u_r]$; namely
$F_m=f_{0,0}$, the $z$-free part of $F_0$ (so $F_m=0$ if $0\notin s(F_0)$, and
$F_m=F_0$ if $m=0$). This shows
\[
F=\sum_{i=1}^{r}q_iN_i+\sum_{i=1}^{m}z^{\beta^{(i)}}\Delta_z^{(\beta^{(i)})}(F_{i-1})+F_m .
\]
If $|\deg_u(F_m)|=\deg(F_m)$, then $F_m\in T$. If $|\deg_u(F_m)|<\deg(F_m)$, then
$F_m\in(x_1,\ldots,x_{r_0})S$. Note that
$\Delta_z^{(\beta^{(i)})}(F_{i-1})\in\mathfrak{h}_{G,S,V^G}\cap
K[x_1,\ldots,x_{r_0},u_1,\ldots,u_r]$ for all $i=1,\ldots,m$. Hence
$\Delta_z^{(\beta^{(i)})}(F_{i-1})\in(x_1,\ldots,x_{r_0})S\cup T$ for all
$i=1,\ldots,m$. The claim is proved.
\end{proof}

\begin{proof}[Proof of Theorem \ref{theorem:maintheoremdegreeboundgenHilbertideal}]
By Theorem \ref{theorem:mainrelativehilbertideal}, the ideal $\mathfrak{h}_{G, S, V^G}$ is generated by homogeneous invariants of degree $\leq|G|$. Now apply Lemma \ref{lemma:completeIntersectionanddegreebound}, with respect to the dual of the triangular basis $\{x_1,\ldots,x_{r_0}, u_{1},\ldots,u_r,z_1,\ldots,z_s\}$ of $V^*$, to get a generating set of $\mathfrak{h}_{G, S}$ as desired.
\end{proof}

\section{Examples}
The proof of Theorem~\ref{theorem:mainrelativehilbertideal} shows that
$\mathfrak{h}_{G,S,V^G}$ is generated by the invariant linear forms $l_\sigma$
($\sigma\in \mathcal{P}$), the orbit products $N_1,\ldots,N_r$, and mixed invariants from $T$. The examples below show that mixed generators may or may
not be needed, depending on the action.

\begin{example}\label{example:singlebireflection}
Let $p$ be an odd prime, let $K=\mathbb{F}_p$ and $V=\mathbb{F}_p^3$, and let
$G=\langle\sigma\rangle$ act on $V^*=K\langle x,u,z\rangle$ by
\[
\sigma(x)=x,\qquad \sigma(u)=u+x,\qquad \sigma(z)=z+u .
\]
The basis $x,u,z$ is triangular, $\sigma$ is a pure bireflection with
$(\sigma-1)V^*=K\langle x,u\rangle$, and $|G|=p$ since $(\sigma-1)^3=0$. In the
notation of Setup~3.3, $P=P_1=\{\sigma\}$, $l_\sigma=x$, $l'_\sigma=u$, and
$(V^G)^\perp=K\langle x,u\rangle$. The orbit of $u$ is
$\{u+cx\mid c\in\mathbb{F}_p\}$, so $N(u)=u^p-x^{p-1}u$. The polynomial
$u^2-xu-2xz$ is invariant.
We claim that
\[
\mathfrak{h}_{G,S,V^G}=(x,\ u^2-xu-2xz)S=(x,u^2)S
\quad\text{and}\quad
\mathfrak{h}_{G,S}=(x,u^2,z^p)S .
\]
In particular, $\mathfrak{h}_{G,S,V^G}$ is not generated by $x$ and $N(u)$, a mixed generator of degree $2$ is needed. Clearly $(x,u^2)S=(x,\,u^2-xu-2xz)S\subseteq\mathfrak{h}_{G,S,V^G}$. 
Let $F\in(x,u)S\cap S^G$ be homogeneous of degree $d$. If
$F\notin(x,u^2)S$, then $uz^{d-1}$ occurs in $F$ with nonzero coefficient, and
$\Delta_z^{(d-1)}(F)$ is an invariant linear form involving $u$, a
contradiction. 
Similarly, if an invariant $F$ of degree $d$ contains $z^d$ with
coefficient $c\neq0$, then $\Delta_z^{(d-1)}(F)$ is an invariant linear form with
$z$-coefficient $dc$, so $p\mid d$, and $F-cN(z)^{d/p}\in(x,u)S\cap S^G$. Hence
$\mathfrak{h}_{G,S}=\mathfrak{h}_{G,S,V^G}+N(z)S=(x,u^2,z^p)S$.
\end{example}

\begin{example}\label{example:irreducible}
Let $K=\mathbb{F}_3$ and $V=\mathbb{F}_3^4$. The group $G=\langle\sigma,\tau\rangle$
acts on $V^*=K\langle x,u_1,u_2,z\rangle$ as follows:
\begin{align*}
&\sigma(x)=x,\quad \sigma(u_1)=u_1-x,\quad \sigma(u_2)=u_2-x\quad\text{and}\quad \sigma(z)=z+u_1-x;\\
&\tau(x)=x,\quad \tau(u_1)=u_1-x,\quad \tau(u_2)=u_2+x\quad\text{and}\quad \tau(z)=z+u_2-x.
\end{align*}
Then $|G|=9$ and $(V^G)^\perp=K\langle x,u_1,u_2\rangle$. Using Singular
\cite{Singular}, we get the primary invariants $x$,
$xu_1-u_1^2+xu_2+u_1u_2+u_2^2-xz$, $x^2u_1-u_1^3$ and the orbit product of $z$,
which has degree $9$. The secondary invariants are $1$, $x^2u_2-u_2^3$ and four
other invariants of degrees $4,7,8$ and $11$, which lie in $(x,u_1^3,u_2^3)S$.
Every primary and secondary invariant of positive degree except the orbit product
of $z$ lies in $(V^G)^\perp S$. Hence
$\mathfrak{h}_{G,S,V^G}=(x,\ u_1^2-u_1u_2-u_2^2,\ u_1^3,\ u_2^3)S
\quad\text{and}\quad
\mathfrak{h}_{G,S}=(x,\ u_1^2-u_1u_2-u_2^2,\ u_1^3,\ u_2^3,\ z^9)S.$
The mixed generator $u_1^2-u_1u_2-u_2^2$ is irreducible over $\mathbb{F}_3$, so,
unlike in Example~\ref{example:general}, $\mathfrak{h}_{G,S,V^G}$ is not a monomial
ideal in any choice of coordinates on $K\langle u_1,u_2\rangle$.
\end{example}

\begin{example}\label{example:general}
Let $K=\mathbb{F}_p$ and $V=\mathbb{F}_p^4$. The group $G=\langle\sigma,\tau\rangle$
acts on $V^*=K\langle x,u_1,u_2,z\rangle$ as follows:
\begin{align*}
&\sigma(x)=x,\quad \sigma(u_1)=u_1,\quad \sigma(u_2)=u_2+x\quad\text{and}\quad \sigma(z)=z+u_1+x;\\
&\tau(x)=x,\quad \tau(u_1)=u_1+x,\quad \tau(u_2)=u_2\quad\text{and}\quad \tau(z)=z+u_2.
\end{align*}
Then
$\mathfrak{h}_{G,S,V^G}=(x,u_1^p,u_1u_2,u_2^p)S$.
Using Singular \cite{Singular}, the invariant $xu_2+u_1u_2-xz$ appears among the
primary and secondary invariants for $p=2,3$, and one checks by hand that it is
invariant in every characteristic.
The invariants $N(u_1)=u_1^p-x^{p-1}u_1$, $N(u_2)=u_2^p-x^{p-1}u_2$ and $xu_2+u_1u_2-xz$ lie in $(V^G)^\perp S$ and are congruent to $u_1^p$, $u_2^p$, $u_1u_2$ modulo $x$. This gives $\mathfrak{h}_{G,S,V^G}\supseteq(x,u_1^p,u_1u_2,u_2^p)S$.  

Conversely, let $F\in((V^G)^\perp S)\cap S^G\setminus (x,u_1^p,u_1u_2,u_2^p)S$ be homogeneous of degree $d$. Write
$F=\sum_{i=1}^{p-1}\bigl(a_iu_1^i+b_iu_2^i\bigr)z^{d-i}+F'$ with  $F'\in(x,u_1^p,u_1u_2,u_2^p)S$ and $(a_i,b_i)\neq(0,0)$ for some $i$. Let $i$ be the smallest such index. A monomial of $F'$ with $z$-exponent at least $d-i$ has degree at most $i<p$ in
$x,u_1,u_2$, so it lies in $(x,u_1u_2)S$, hence $\Delta_z^{(d-i)}F'\in (x, u_1u_2)S$. Since $z$ is a terminal variable,
\[
F_1:=\Delta_z^{(d-i)}(F)=a_iu_1^i+b_iu_2^i+\Delta_z^{(d-i)}F'\in S^G.\]
As $\tau(u_1)=u_1+x$ and $\tau(z)=z+u_2$, the map $\tau-1$ sends $xS$ into
$(x^2,xu_2)S$ and $u_1u_2S$ into $u_2S$, so $\tau(\Delta_z^{(d-i)}F')-\Delta_z^{(d-i)}F'\in(x^2,u_2)S$. Hence
\[
0=\tau(F_1)-F_1\equiv a_i\bigl((u_1+x)^i-u_1^i\bigr)\equiv i\,a_i\,x\,u_1^{i-1}
\pmod{(x^2,u_2)S},
\]
and $a_i=0$, since $1\le i\le p-1$. Similarly, $\sigma(u_2)=u_2+x$ and
$\sigma(z)=z+u_1+x$ give $\sigma(\Delta_z^{(d-i)}F')-\Delta_z^{(d-i)}F'\in(x^2,u_1)S$ and
$\sigma(F_1)-F_1=0\equiv i\,b_i\,x\,u_2^{i-1}\pmod{(x^2,u_1)S}$, so $b_i=0$, a contradiction.

\end{example}

\begin{example}\label{example:nomixed}
Let $K=\mathbb{F}_2$ and $V=\mathbb{F}_2^4$, and let $G=\langle\sigma,\tau,\gamma\rangle$
act on $V^*=K\langle x,u_1,u_2,z\rangle$ as follows:
\begin{align*}
&\sigma(x)=x,\quad \sigma(u_1)=u_1,\quad \sigma(u_2)=u_2+x,\quad \sigma(z)=z+u_1+x;\\
&\tau(x)=x,\quad \tau(u_1)=u_1+x,\quad \tau(u_2)=u_2,\quad \tau(z)=z+u_2;\\
&\gamma(x)=x,\quad \gamma(u_1)=u_1+x,\quad \gamma(u_2)=u_2,\quad \gamma(z)=z+x+u_2.
\end{align*}
Thus $\langle\sigma,\tau\rangle$ is the group of Example~\ref{example:general}
with $p=2$. The elements $\sigma,\tau,\gamma$ are
commuting pure bireflections of order $2$, $|G|=8$, and
$(V^G)^\perp=K\langle x,u_1,u_2\rangle$.

Using Singular \cite{Singular}, we get the primary invariants $x$, $xu_1+u_1^2$,
$xu_2+u_2^2$ and the orbit product of $z$, which has degree $8$. The secondary
invariants are $1$, $u_1^2u_2+u_1u_2^2+x^2z+xz^2$, and two invariants of degrees
$5$ and $8$ which lie in $(x,u_1^2,u_2^2)S$. Every primary and secondary invariant
of positive degree except the orbit product of $z$ lies in $(V^G)^\perp S$.
Hence $\mathfrak{h}_{G,S,V^G}=(x,\ xu_1+u_1^2,\ xu_2+u_2^2)S=(x,u_1^2,u_2^2)S
\quad\text{and}\quad
\mathfrak{h}_{G,S}=(x,u_1^2,u_2^2,z^8)S.$
So $\mathfrak{h}_{G,S,V^G}$ is generated by $x$ and the orbit products of $u_1$
and $u_2$, and no mixed generator is needed. 
\end{example}

\subsection*{Acknowledgments}
The original draft was prepared without any AI assistance. The authors used Claude (Anthropic), to check the proofs, verify the examples computationally and to improve the clarity and language of the manuscript. The authors take full responsibility for the content of this manuscript.

\bibliographystyle{plain}





\end{document}